\documentclass{svproc}
\usepackage{makeidx}  
\makeindex
\usepackage[hyphens]{url}
\usepackage{amssymb}
\usepackage{graphicx}
\usepackage{multirow}
\usepackage{booktabs}
\usepackage{algorithm}
\usepackage{algpseudocode}
\usepackage{comment}

\usepackage{mathtools}

\usepackage{dirtytalk}
\usepackage{xspace}
\usepackage{xcolor}
\usepackage{siunitx}
\usepackage[breaklinks]{hyperref}
\usepackage{cleveref}

\let\origdoublepage\cleardoublepage
\newcommand{\clearemptydoublepage}{%
  \clearpage
  {\pagestyle{empty}\origdoublepage}%
}

\begin{document}


\clearemptydoublepage
%
%
%
%
\newcommand{\KASR}{\mathcal{R}}
%
%
%

\title{Coupling Compartmental and Neural Models: Cholera Forecasting from Routine Surveillance in the DRC}
\titlerunning{Compartmental--Neural Cholera Forecasting in the DRC}
\author{Selain K. Kasereka\inst{1} \and
Kasra Mortsa\inst{1} \and
Mahmoud Hamed\inst{1} \and
Eric M. Mafuta\inst{2} \and
Kyandoghere Kyamakya\inst{1}\thanks{Corresponding author.}}
\authorrunning{S. K. Kasereka et al.}
\institute{Institute of Smart System Technologies, University of Klagenfurt,
9020 Klagenfurt am W\"orthersee, Austria \and
School of Public Health, Faculty of Medicine, University of Kinshasa,
Kinshasa, Democratic Republic of the Congo}
\maketitle              
\begin{abstract}
Cholera is resurgent in the Democratic Republic of the Congo (DRC):
2025 was its worst outbreak in 25 years (\num{64427} cases). Physics-guided
neural ODEs (PG-NODE) promise mechanistic models with time-varying
transmission, but have not been trained on real data. We train a PG-NODE
end-to-end on 238 weeks (2022--2026) of national suspected-case counts
from SNIS, the country's DHIS2 platform, using an SIARW skeleton with an
environmental reservoir and a negative-binomial observation model. We
compare network inputs restricted to time and season with full-state
inputs, and evaluate 1--8-week probabilistic forecasts over 65 rolling
origins against persistence, ARIMA, fixed-parameter mechanistic models
and a neural ODE. The PG-NODE trained stably and fitted far better than
fixed-parameter models, but forecast worse: persistence had the lowest
weighted interval score, and the PG-NODE variants scored 2.5--3.8 times
worse. Ablations show the neural terms bypassing the mechanism, and
profile likelihoods, read against a large optimisation-noise band, show
that national counts identify neither the direct/waterborne split nor an
ascertainment change at outbreak declaration. Since DHIS2 records
reporting completeness per health zone and week, modelling it at zone
level is the indicated next step.

\end{abstract}

\section{Introduction}

Cholera has been endemic in the eastern DRC for decades, with foci around
the Great Lakes from which epidemics spread along rivers and roads
\cite{KAS:BOM2008,KAS:TAT2024}. In 2025 the country recorded
\num{64427} cases and \num{1888} deaths, its worst outbreak in 25 years
\cite{KAS:UNI2025}, and a further \num{28567} cases were reported between
January and May 2026, the highest count in the WHO African Region
\cite{KAS:WOR2026}.

Compartmental cholera models couple human infection to an aquatic
reservoir of \textit{Vibrio cholerae} \cite{KAS:COD2001} and separate
direct from waterborne transmission \cite{KAS:TIE2010}, but fixed
parameters struggle when transmission changes with displacement,
flooding, water access and vaccination. Hybrid models that place a neural
network inside an ODE let rates vary while keeping the mechanistic
structure \cite{KAS:CHE2018,KAS:RAC2020}. Physics-guided neural
ODEs (PG-NODE) were recently proposed for tuberculosis
\cite{KAS:KAS2026}, but their neural components were not trained
on data; this was left as future work.

We take that step for cholera, using the data ministries routinely hold:
aggregate weekly counts from SNIS, the DRC's DHIS2 platform
\cite{KAS:DEH2019}. Such counts have time-varying completeness,
late entries, and increased case finding after an outbreak declaration
(5 May 2025). A flexible transmission term will absorb such reporting
changes as if they were transmission. Our contributions are: (i)~we train
a PG-NODE end-to-end on 238 weeks of routine data and evaluate it as a
probabilistic forecaster against statistical, mechanistic and neural
comparators; (ii)~we test what the network learns when it sees only time
and season (\emph{restricted}) versus the epidemic state
(\emph{full-state}, as originally proposed), via ablation and state
perturbation; (iii)~we use profile likelihoods to quantify what national
counts can identify.

\section{Data}\label{KAS:sec:data}

The series contains weekly national counts of suspected cholera cases
from SNIS, ISO weeks 2020-W01 to 2026-W30, without geographic breakdown
or reporting metadata. The 2020--2021 values are implausible (2020: 436
cases, 26 of 53 weeks zero, runs of identical values up to 16 weeks), so
we model 2022-W01 to 2026-W30: 238 weeks and \num{157387} cases. Compared
with national totals published by WHO and UNICEF for five periods
between 2023 and 2026, the extract contains only 0.63--0.82 of the
published figures, lowest for the most recent period
\cite{KAS:UNI2025,KAS:WOR2026}. A second extract
taken in October 2026 revised the shared 2026 weeks upwards by 1.9\% in
total and the last week by 15\%. Reporting is thus not constant over
time. Weekly counts are strongly autocorrelated (lag-1 correlation of log
counts 0.92) and have no stable seasonal peak (Fig.~\ref{KAS:fig:fits}a).

\section{Methods}\label{KAS:sec:methods}

\paragraph{Mechanistic skeleton.} Infections are symptomatic ($I$) or
asymptomatic ($A$); $w$ is the normalised environmental concentration of
\textit{V.~cholerae}, $R$ loses immunity at rate $\sigma$, and births
balance deaths at rate $\mu$:
\begin{equation}
\begin{aligned}
\dot S &= \mu N - \lambda S + \sigma R - \mu S, &
\dot I &= p\lambda S - (\gamma+\mu) I + \delta(t),\\
\dot A &= (1-p)\lambda S - (\gamma+\mu) A, &
\dot R &= \gamma (I + A) - (\sigma+\mu) R - \delta(t),\\
\dot w &= \delta_W \big((I + \eta A)/N - w\big), &
\lambda(t) &= \beta_I (I+\eta A)/N + \beta_W(t)\, w .
\end{aligned}
\label{KAS:eq:model}
\end{equation}
The term $\beta_W w$ is the linear limit of Codeço's saturating dose
response \cite{KAS:COD2001}, with $w$ scaled so that its equilibrium
equals the infectious prevalence. The correction $\delta(t)$ moves people
between $I$ and $R$, so $S+I+A+R=N$ holds exactly, as in the
mass-conserving device of the original PG-NODE \cite{KAS:KAS2026};
the physics penalty is then unnecessary. With
$D=(p+(1-p)\eta)/\gamma$, the effective reproduction number is
$\KASR(t)=(\KASR_I+\KASR_W(t))S/N$ with $\KASR_I=\beta_I D$, $\KASR_W=\beta_W D$.
Fixed constants: $\gamma=0.2$ and
$\delta_W=0.33$\,d$^{-1}$ \cite{KAS:COD2001}, $p=0.2$, $\eta=0.1$,
$\sigma^{-1}=3$\,y, $\mu^{-1}=61$\,y, $N=109.3$ million \cite{KAS:NAT2024}.
Because $S/N\ge0.992$ throughout, the system is nearly linear and $p$,
$\eta$ and the reporting probability $\rho$ only set the scale of the
unobserved infection pool (checked numerically for $\rho\in\{0.1,1\}$).

\paragraph{Observation model.} With $C(t)=\int_0^t\gamma I\,ds$, the
weekly count is
$y_k\sim\mathrm{NegBin}(m_k,\phi)$,
$m_k=\rho\,e^{\kappa\mathbf{1}[t_k\ge t_{\mathrm{decl}}]}(C(t_{k+1})-C(t_k))$,
with $\rho=0.5$. The ascertainment step $\kappa$ at the outbreak
declaration is zero except in the profile analysis.

\paragraph{Neural components.} One network (two hidden layers of 32 tanh
units, as in \cite{KAS:KAS2026}) outputs $(g,h)$:
$\KASR_W(t)=\operatorname{softplus}(g_\theta(\mathbf{u}))$ and
$\delta(t)=\tau\bar I\tanh(h_\theta(\mathbf{u}))$, where $\bar I$ is the
mean infectious stock implied by the data and $\tau=0.05$. \emph{Restricted}
inputs are $\mathbf{u}=[\min(t,t_o)/T$, two annual harmonics$]$, with the
trend frozen at the forecast origin $t_o$. \emph{Full-state} inputs add
log-centred $I$, $A$, $w$ and cumulative infection.

\paragraph{Training.} We minimise the mean negative-binomial NLL plus
$10^{-4}\lVert\theta\rVert^2$ and $0.1$ times the mean squared normalised
correction. Parameters are the weights, $\KASR_I$, $I(0)$ and $\phi$.
Equation~\eqref{KAS:eq:model} is integrated by fixed-step RK4 (three steps
per week) with backpropagation through the solver, using Adam with warm-up and cosine decay. All hyperparameters
were fixed before evaluation.

\paragraph{Comparators and evaluation.} We compare persistence, ARIMA
with Fourier terms on $\log(1+y)$, SIARW with constant or seasonal $\KASR$
($\delta\equiv0$), a three-dimensional neural ODE without mechanistic
structure, and both PG-NODE variants. Every two weeks from 2024-W01, each
model is refitted on all prior data (best of two initialisations for
neural models) and forecasts 1--8 weeks ahead. ODE-based predictive
distributions combine the mean trajectory with a log-normal random walk
calibrated on the previous 52 weeks (also used by persistence) and
negative-binomial noise. We score with the weighted interval score (WIS)
\cite{KAS:BRA2021}, also on the $\log(1+y)$ scale,
and interval coverage. Scores use finally reported data, so they are
optimistic relative to real time \cite{KAS:FUN2019}.

\paragraph{Identifiability.} We profile \cite{KAS:RAU2009} $\KASR_I$,
$e^\kappa$ and $\delta_W$ for the restricted PG-NODE on the full window.
Because neural fits may not reach their optimum, we refitted the
reference configuration six times from different initialisations and
treat a profiled value as excluded only if it lies outside this replicate
spread.

\section{Results}\label{KAS:sec:results}

\begin{figure}[t]
\centering
\includegraphics[width=0.92\textwidth]{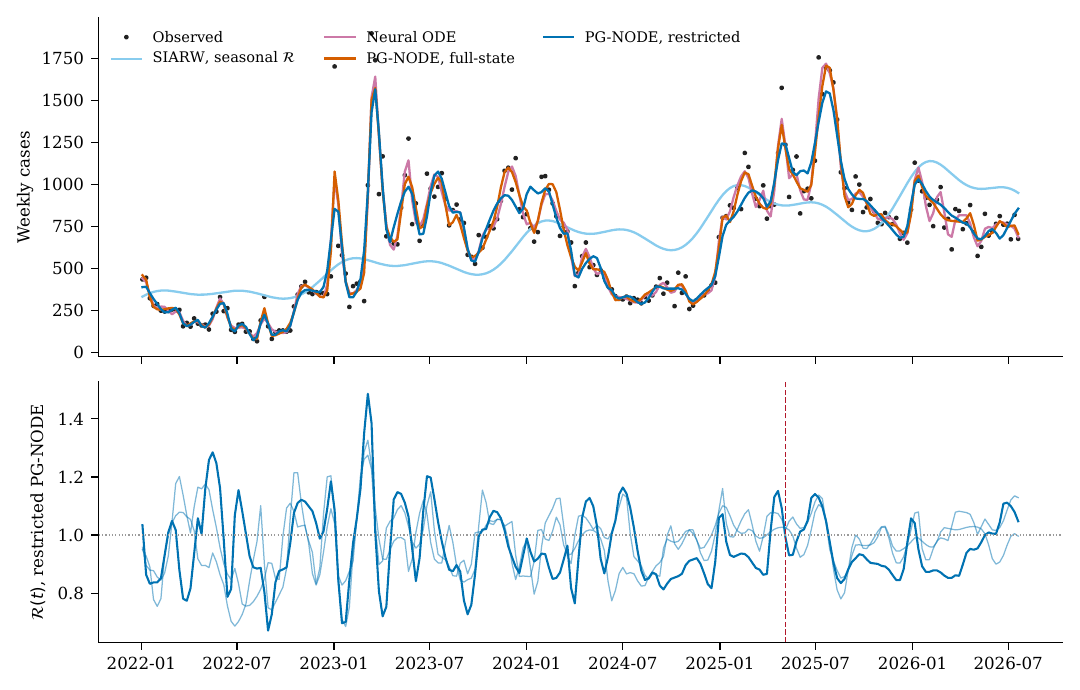}
\caption{(a) Observed weekly suspected cases (national SNIS) and
full-window fitted means. (b) Weekly $\KASR(t)$ from the restricted PG-NODE
(dark: best of three initialisations). Dashed line: outbreak declaration.}
\label{KAS:fig:fits}
\end{figure}

\paragraph{Training on routine surveillance.} All models trained to
finite optima (Fig.~\ref{KAS:fig:fits}). Mean training NLL per week was 7.08
and 7.05 for the constant and seasonal SIARW versus 5.80 (restricted
PG-NODE), 5.61 (full-state) and 5.61 (neural ODE): fixed-parameter models
cannot follow the succession of waves, while the full-state PG-NODE fits
as well as an unconstrained neural ODE. Mass was conserved to a relative
error of $1.6\times10^{-15}$. The restricted model estimates $\KASR(t)$
between 0.67 and 1.49. However, six replicate fits differing only in
initialisation reached NLLs spanning 63 units, far more than the 1.92
units underlying a 95\% profile interval; their mean $\KASR(t)$ ranged only
from 0.94 to 0.99.

\begin{figure}[t]
\centering
\includegraphics[width=0.8\textwidth]{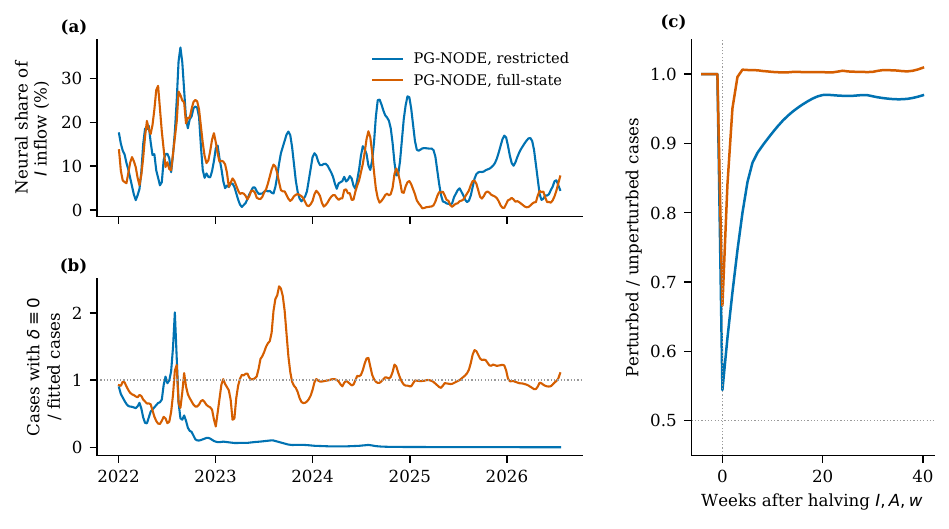}
\caption{(a) Share of the inflow into $I$ from the correction $\delta$.
(b) Cases after re-integration with $\delta\equiv0$, relative to the
fit. (c) Cases after halving $I$, $A$, $w$ at week 150, relative to the
unperturbed trajectory.}
\label{KAS:fig:ablation}
\end{figure}

\paragraph{What the neural terms learn (Fig.~\ref{KAS:fig:ablation}).} The
correction supplies on average 10.5\% of the inflow into $I$ in the
restricted variant and 6.7\% in the full-state variant. Re-integrating
with $\delta\equiv0$ changes the full-state trajectory by a median of
10\% but collapses the restricted one (98\%): with mean $\KASR(t)$ just
below 1, the restricted epidemic is sustained by the correction acting
as a state-independent, importation-like source. Halving $I$, $A$ and $w$
at week 150 reveals the opposite failure in the full-state variant: cases
return to 1.01 of the unperturbed trajectory within four weeks, faster
than any mechanistic timescale, because the network reads the depleted
state and raises transmission to compensate. It encodes the trajectory
itself, so the mechanism no longer governs the response to an
intervention. Loosening its bound ($\tau=0.2$) lowers mean $\KASR(t)$ to 0.57.

\begin{figure}[t]
\centering
\includegraphics[width=\textwidth]{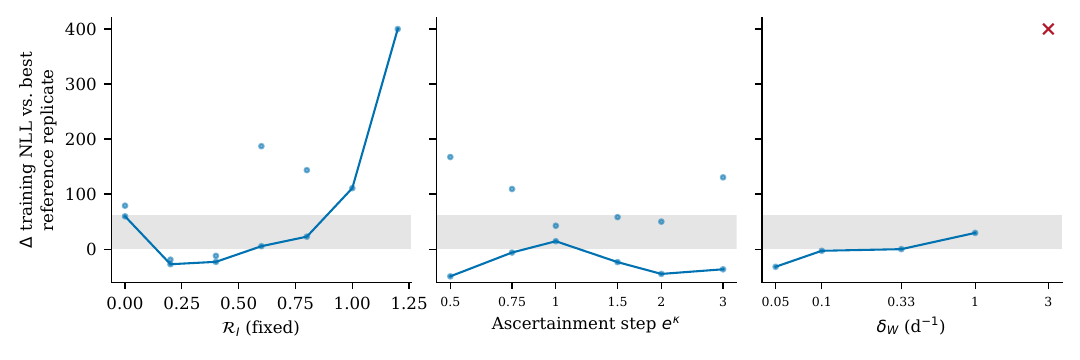}
\caption{Profile likelihoods for the restricted PG-NODE. Grey band:
spread between six replicate fits of the reference configuration.}
\label{KAS:fig:profiles}
\end{figure}

\paragraph{Identifiability (Fig.~\ref{KAS:fig:profiles}).} Values of $\KASR_I$
from 0 to 0.8 fit within or near the replicate spread, so national counts
do not determine the split between direct and environmental transmission;
only $\KASR_I\ge1$ is excluded. $\delta_W$ is not identified between 0.05
and 1\,d$^{-1}$. All values of $e^\kappa$ from 0.5 to 3 lie within the
replicate spread: an unchanged reporting fraction at the declaration
cannot be distinguished from a halving or tripling, as the flexible
transmission term absorbs the difference. Given the optimisation noise,
the profiles show which values are \emph{not excluded}, not 95\%
intervals.

\paragraph{Forecast performance (Table~\ref{KAS:tab:scores}).} The
full-state PG-NODE failed at 2 of 67 origins, which were excluded for all
models (508 paired forecasts per model). Persistence had the lowest WIS,
ARIMA was second, and all ODE-based models were worse. No neural model
beat the constant-$\KASR$ SIARW. The restricted PG-NODE was worst (57\% of
its WIS from overprediction), degrading from $\times1.79$ at one week to
$\times4.14$ at eight weeks and especially when the epidemic was growing
at the origin: with the trend frozen, it extrapolates the last fitted
growth rate. Neural models' 50\% and 95\% intervals were too narrow,
whereas persistence was close to nominal.

\begin{table}[t]\centering\footnotesize\setlength{\tabcolsep}{3.5pt}
\caption{Forecasts over 65 origins, horizons 1--8 weeks. WIS in cases;
rel.: relative to persistence, overall, on the $\log(1+y)$ scale, at
$h=1$ and $h=8$, and by phase at the origin; C50/C95: interval coverage.}
\label{KAS:tab:scores}
\begin{tabular}{lrrrrrrrrr}\toprule
Model & WIS & rel. & log & $h{=}1$ & $h{=}8$ & growth & decline & C50 & C95\\\midrule
Persistence & \textbf{123} & 1.00 & 1.00 & 1.00 & 1.00 & 1.00 & 1.00 & 64\% & 97\%\\
ARIMA + Fourier & 145 & 1.18 & 1.28 & 1.11 & 1.17 & 1.05 & 1.30 & 50\% & 95\%\\
SIARW, constant $\KASR$ & 233 & 1.90 & 1.92 & 3.10 & 1.59 & 1.52 & 2.23 & 60\% & 100\%\\
SIARW, seasonal $\KASR$ & 303 & 2.46 & 2.21 & 3.93 & 2.08 & 1.88 & 2.99 & 52\% & 100\%\\
Neural ODE & 258 & 2.10 & 1.92 & 1.36 & 2.10 & 2.34 & 1.89 & 39\% & 85\%\\
PG-NODE, full-state & 312 & 2.53 & 3.05 & 1.71 & 2.56 & 2.38 & 2.67 & 30\% & 73\%\\
PG-NODE, restricted & 470 & 3.83 & 2.35 & 1.79 & 4.14 & 5.16 & 2.64 & 30\% & 82\%\\
\bottomrule\end{tabular}
\end{table}

\section{Discussion and Conclusion}\label{KAS:sec:discussion}

\paragraph{Training works; forecasting did not.} A PG-NODE can be
trained end-to-end on routine national surveillance, conserves mass
exactly and fits waves that fixed-parameter models miss, yet it forecast
worse than persistence at every horizon. A flexible transmission term
fitted to noisy counts yields a noisy growth rate at the end of the
window, which compounds over eight weeks; persistence carries no growth
rate, and with lag-1 autocorrelation of 0.92 it is hard to beat, as in
other real-time comparisons \cite{KAS:FUN2019}. A useful hybrid
probably needs to assimilate the latest observations, e.g.\ by filtering.

\paragraph{Restricting inputs is necessary but not sufficient.} With
full-state inputs the network learns the trajectory and overrides the
mechanism; with restricted inputs the mass-conserving correction still
acts as a source of infections. Constraints such as a zero-mean
correction or tying it to an observed importation covariate are a
natural next step.

\paragraph{What national counts cannot identify.} Neither the
direct/environmental split, consistent with earlier analyses
\cite{KAS:TIE2010,KAS:EIS2013}, nor vibrio
persistence, nor an ascertainment change at the declaration is
identified, while the data show that reporting does vary (0.63--0.82 of
published totals; upward revisions of recent weeks). Because fits
differing only in initialisation differ by up to 63 NLL units, we
recommend that neural-hybrid studies report replicate spread alongside
any likelihood-based result.

\paragraph{Limitations.} One national series mixes endemic and epidemic
regions; vaccination is not represented and is absorbed into $\KASR(t)$;
scores use final rather than real-time data; hyperparameters were not
tuned, to avoid biasing the comparison.

\paragraph{Conclusion.} On national weekly counts, PG-NODEs did not
forecast better than simple baselines, and their flexibility came partly
from neural terms bypassing the mechanism. The observation process,
rather than a larger transmission model, is the next thing to model:
DHIS2 already records reporting completeness for each health zone and
week, which can enter the observation model as an offset.

\paragraph{Ethics, data and code.} This is a secondary analysis of
aggregate national counts with no individual-level or identifiable data;
consent was not applicable. The series is available from the authors
subject to the Ministry of Public Health's authorisation; code is at
\url{https://github.com/sedjokas/PG-NODE-for-Cholera-DRCongo}


\subsubsection{\ackname} This research was partially supported through
a scholarship under the Austrian SASTE (Supporting African Science and
Tertiary Education) programme, sponsored by Mr. Wolfgang Huber, whom we
sincerely thank.



\clearpage
\renewcommand{\indexname}{Author Index}
\printautindex

\end{document}